\documentclass[12pt,leqno]{amsart}
\usepackage{latexsym,amsmath,amsfonts,amssymb,cite}
\usepackage{color,latexsym,amsmath,amsthm,amsfonts,amssymb,xcolor,verbatim,relsize}

 \scrollmode

\newtheorem{thm}{Theorem}[section]

\newtheorem{lem}[thm]{Lemma}
\newtheorem{rem}[thm]{Remark}
\newtheorem{prop}[thm]{Proposition}
\newtheorem{cor}[thm]{Corollary}
\newtheorem{que}[thm]{Question}
\newtheorem {ex}[thm]{Example}

\newcommand{\wt}{\widetilde}
\newcommand{\wh}{\widehat}

\def\vL{\varLambda}
\def\vt{\vartheta}

\def\mcL{{\mathcal L}}
\def\mcS{{\mathcal S}}
\def\mcI{{\mathcal I}}
\def\mcJ{\mathcal J}

\def\mcP{{\mathcal P}}

\def\mcT{{\mathcal T}}
\def\mcB{{\mathcal B}}
\def\mcC{{\mathcal C}}

\def\mcK{{\mathcal K}}
\def\mcM{\mathcal M}
\def\mcN{\mathcal N}
\def\mcS{\mathcal S}
\def\mcT{\mathcal T}

\def\mfA{{\mathfrak A}}
\def\mfB{{\mathfrak B}}
\def\mfC{{\mathfrak C}}

\def\emp{\emptyset}

\def\mcN{\mathcal N}
\def\smi{\setminus}

\def\tr{\triangle}

\begin{document}

\title{Exceptional liftings and measures}
\author{Kazimierz Musia\l}
\address{Institut of Mathematics, Wroc{\l}aw University,  Pl. Grunwaldzki  2/4, 50-384 Wroc{\l}aw (Poland), Orcid Id: 0000-0002-6443-2043}
\email{kazimierz.musial@math.uni.wroc.pl}
\date{\today}

\begin{abstract}We answer two questions posed in \cite{mms2,bmms1} and  concerning existence of liftings in products of measurable spaces with negligibles. More precise formulations concerning measure spaces are below (in a particular case). The analogue questions are also under consideration in case of product spaces being Baire spaces.

Let $(X\times{Y}, \mfA\wh\otimes\mfB,P\wh\otimes{Q})$ be the complete product of complete probability spaces  $(X,\mfA,P)$ and $(Y,\mfB,Q)$. Then there exist liftings $\rho$ on   $(X,\mfA,P)$, $\sigma$ on $(Y,\mfB,Q)$, and $\pi$ on the product with the following properties:
\begin{align*}
&
\rho\bigl([\pi(A\times{Y})]^y\bigr)=\rho(A)\quad\mbox{if}\quad A\in\mfA\;\mbox{and }y\in{Y}\\
&
\sigma\bigl([\pi(X\times{B})]_x\bigr)=\sigma(B)\quad\mbox{if}\quad\; B\in\mfB\;\mbox{and }x\in{X}\\
&
[\pi(E)]_x=\sigma\bigl([\pi(E)]_x\bigr)\;\;P-\mbox{a.e.}\quad\mbox{if}\quad E\in\mfA\wh\otimes\mfB\\
&
[\pi(E)]^y=\rho\bigl([\pi(E)]^y\bigr)\;\;Q-\mbox{a.e.}\quad\mbox{if}\quad E\in\mfA\wh\otimes\mfB
\end{align*}

\end{abstract}


\maketitle

\section{Introduction}
The main topic of the paper is the problem of the existence of liftings possessing desirably measurable sections in products of topological spaces, and in products of measure spaces.  The serious investigation of such a problem began in \cite{mms2}. It has been proven there that if $(X,\mfA,P)$ and $(Y,\mfB,Q)$ are two complete probability spaces and $(X\times{Y},\mfA\wh\otimes\mfB,P\wh\otimes{Q})$ is their complete direct product, then there exist liftings $\rho$ on $\mfA$, $\sigma$ on $\mfB$ and $\pi$ on $\mfA\wh\otimes\mfB$ with the following properties:
\begin{align}
&\forall\;A\in\mfA\;\forall\;B\in\mfB\;\pi(A\times{B})=\rho(A)\times\sigma(B);\notag\\
&\forall\;E\in\mfA\wh\otimes\mfB\;[\pi(E)]^y=\rho\bigl([\pi(E)]^y\bigr)\quad \quad\mbox{for every}\;y\in{Y}.\label{e5}
\end{align}
A similar theorem has been proven in \cite[Theorem 5.1]{bmms1} in case of Baire spaces.  In that case the space $X\times{Y}$ is assumed to be a Baire space, the $\sigma$-algebras are replaced by the sets with the Baire property ($\mfB_c(X),\mfB_c(Y)$ and $\mfB_c(X\times{Y})$). The $\sigma$-ideals of sets of measure zero are replaced by the corresponding meager sets. The main result looks the same as above, but now the liftings $\rho$ and $\sigma$ are arbitrary.

In \cite{bmms2} a more topological approach was applied and the family of sets of measure zero was enlarged by the so called two-sided nil sets.

In \cite{mms1,mu25,mu28,smm} the problem of the existence of  liftings with lifting invariant sections was investigated in the presence of regular product conditional probability, but that is beyond the scope of the main topic of this paper.

In \cite{smm18} the above problem has been investigated in case of arbitrary $\sigma$-ideals but from the point of view of the existence of product liftings satisfying not only \eqref{e5} but also a similar equation for the second coordinate.

The  two questions formulated below are the starting point for the investigations in this paper. Let $(X,\mfA,P)$ and $(Y,\mfB,Q)$ be two complete probability spaces, and $(X\times{Y},\mfA\wh\otimes\mfB,P\wh\otimes{Q})$ be their complete direct product. $\Lambda(P)$ denotes the collection of all liftings on $(X,\mfA,P)$.
\begin{que}\cite[Question 4.7]{mms2} \rm
Do there exist $\rho\in\Lambda(P),\, \sigma\in\Lambda(Q)$ and
$\pi\in\Lambda(P\widehat\otimes{Q})$ such that $\pi(A\times{B})=\rho(A)\times\sigma(B)$ for all $A\times{B}\in\mfA\times\mfB$, and
for each $E\in\mfA\widehat\otimes \mfB$ there exist $M_E\in\mfA_0$
and $N_E\in \mfB_0$ with the following properties:
\begin{equation}\label{e100}
\rho\bigl([\pi(E)]^y\bigr)=[\pi(E)]^y\:\,\mbox{if }y\notin N_E\quad\mbox{and}\quad
\sigma\bigl([\pi(E)]_x\bigr)=[\pi(E)]_x\;\,\mbox{if }x\notin M_E.
\end{equation}
\end{que}
\begin{que}\label{q2}\cite[Question 6.11]{bmms1} \rm
Let $X\times{Y}$ be a Baire space. Assume also, if necessary, that
$(X,Y)$ and $(Y,X)$ have the Kuratowski-Ulam property. Do there exist (strong)
liftings $\rho\in\vL\bigl({\mathcal
M}(X)\bigr)$, $\sigma\in\vL\bigl({\mathcal M}(Y)\bigr)$ and
$\pi\in\vL\bigl({\mathcal M}(X\times Y)\bigr)$ ($\mcM(Z)$ denotes the meager subsets of $Z$ and $\mfB_c(Z)$ is the family of sets with the Baire property) such that $\pi(A\times{B})=\rho(A)\times\sigma(B)$ for all $A\times{B}\in\mfB_c(X)\times\mfB_c(Y)$,  and  for each $E\in{\mathfrak
B}_c(X\times Y)$ there exist sets $M_E\in{\mathcal M}(X)$ and
$N_E\in{\mathcal M}(Y)$ with the property that whenever $x\notin
M_E$ and $y\notin N_E$, then
\[
[\pi(E)]_x=\sigma\bigl([\pi(E)]_x\bigr)\quad\mbox{and}\quad
[\pi(E)]^y=\rho\bigl([\pi(E)]^y\bigr)?
\]
\end{que}
It is the aim of this work to present more general results that give affirmative answers to the above questions, if the product property is a little bit weakened.
\section{Preliminaries}
Throughout, we consider triples   $(X,\mfA,\mcI)$,
where $X$ is a non-void set, $\mfA$ is a $\sigma$-algebra of
subsets of $X$, and $\mcI\subset\mfA$ is a
$\sigma$-ideal in $\mfA$. $\mcP(X)$ denotes the family of all subsets of $X$.

Such structures are called in \cite{frd}  \textbf{measurable spaces with
negligibles} (shortly: \textbf{msn}).  $\mfA$ is $\mcI$-\textbf{complete} (or $(X,\mfA,\mcI)$ is complete) if $X\notin\mcI$, and
 $I\in\mcI$ provides  $\mcP(I)\subset\mcI$. The completion of $\mcI$ is denoted by $\wh\mcI$.

A set $A\in{\mathfrak A}\setminus{\mathcal I}$ is an ${\mathcal
I}$-{\bf atom} of ${\mathfrak A}$ if $A$ cannot be decomposed into
two disjoint elements of ${\mathfrak A}\setminus{\mathcal I}$.

$A\subseteq_{\mcI}B$  means
$A\setminus B\in\mcI$ and  $A=_{\mcI}B$ whenever  $A\subseteq_{\mcI}B$ and  $B\subseteq_{\mcI}A$.
The $\sigma$-algebra generated by a family ${\mathcal F}$ of subsets of $X$ is denoted by $\sigma({\mathcal F})$. $A^c:=X\smi{A}$.

A set $E\subseteq X$ has an {\bf $\mfA$-measurable cover} if there exists
a set $W\in\mfA$ such that $E\subseteq W$ and ${\mathcal
P}(A\setminus E)\cap\mfA\subseteq\mcI$. A msn $(X,\mfA,\mcI)$ has the \textbf{cover property} if every $A\subset{X}$ has an $\mfA$-measurable cover.
$(X,\mfA,\mcI)$  satisfies the countable chain property (\textbf{ccc}) if every collection $\mcC\subset\mfA\smi\mcI$ of pairwise disjoint sets is at most countable. If $(X,\mfA,\mcI)$ satisfies the ccc, then it has also the cover property.

A subset $A$ of a topological space $X$ is {\bf nowhere dense} if
the interior of its closure is empty.  A set $M\subseteq X$ is {\bf
meager} or of the {\bf first category} if it is expressible as a
union of a sequence of nowhere dense sets.
  A set $A\subseteq X$ has the {\bf Baire property} if it can be represented in the form
$A=G\triangle N$, where $G$ is open and $N$ is meager. A
topological space $X$ is called a {\bf Baire space} if every
non-empty open set in $X$ is non-meager.
${\mathcal M}(X)$ denotes the collection of all meager subsets of
the topological space $X$, and ${\mathfrak B}_c(X)$  denotes the
$\sigma$-algebra of sets possessing the Baire property.  $\mcB(X)$ is the family of all Borel subsets of $X$.

\textbf{Lower densities} and \textbf{liftings} on $(X,\mfA,\mcI)$ are
defined exactly in the same way as densities and liftings for
measure spaces (see \cite{it} or \cite{smm2}), only sets of measure zero are now replaced by negligibles.

Since all densities considered in this paper are lower densities, I will use the word ``density'' instead of ``lower density''.
 The family of all densities  on
 $(X,\mfA,\mcI)$ is denoted by $\vartheta({\mathcal
I})$, and the family of all liftings by $\vL({\mathcal I})$.   If $\delta,\tau\in\vt(\mcI)$, then we write $\delta\prec\tau$ if $\delta(E)\subset\tau(E)$ for every $E\in\mfA$. Each
density $\delta\in\vartheta\bigl({\mathcal I}\bigr)$ generates a
collection of liftings $\rho$  such that  $\delta\prec\rho$.

If $P$ is a probability measure on $(X,\mfA)$, then   the symbols $\vt(P)$ and $\vL(P)$ will be applied.
$A\vt(P)$ is the family of all admissible densities on $((X,\mfA,P))$ and $AG\vL(P)$ denotes the family of all admissibly generated liftings on  $(X,\mfA,P)$ (see \cite{mms2} for the definitions). $\mfA_0:=\{A\in\mfA: P(A)=0\}$. $\wh\mfA$ denotes the completion of $\mfA$ with respect to $P$.
If $E\subset{X\times{Y}}$, $x\in{X}$ and $y\in{Y}$, then $E_x:=\{y\in{Y}:(x,y)\in{E}\}$ and $E^y:=\{x\in{X}: (x,y)\in{E}\}$.

Let $(X,\mfA,\mcI)$ and $(Y,\mfB,\mcJ)$ be respectively  $\mcI$-complete and $\mcJ$-complete msn. An msn $(X\times{Y},\mfC,\mcK)$ is called the complete product  of these spaces if
 $\mcK\subset\mfC$ is a complete $\sigma$-ideal in the $\sigma$-algebra $\mfC\supset\mfA\otimes\mfB$ ({\rm=the $\sigma$-algebra generated by the product algebra $\mfA\times\mfB$}), and $\mcI\times{Y}\cup{X}\times\mcJ\subset\mcK$.  The triple   $(\mcI,\mcJ,\mcK)$ (or $[(X,\mfA,\mcI),(Y,\mfB,\mcJ),(X\times{Y},\mfC,\mcK)]$) is said to have the Kuratowski-Ulam property  (KUP) if
\[
\forall\;F\in\mcK\;\;\{x\in{X}\colon F_x\notin\mcJ\}\in\mcI\quad\mbox{and}\quad\{y\in{Y}\colon F^y\notin\mcI\}\in\mcJ\,.
\]
The above properties are the constant assumptions concerning all the results presented in this paper.

In case of measure spaces the counterpart of the KUP is the well known Fubini Property.

Taking into account the requirements of this paper, and generally accepted terminology in case of topological spaces,
If $\delta\in\vt(\mcI)\, [\vL(\mcI)]$ and $\tau\in\vt(\mcJ) \,[\vL(\mcJ)]$, then $\delta\otimes\tau$ denotes the collection of all densities [liftings] $\varphi$ defined on $\mfC$, and satisfying for every $A\times{B}\in\mfA\times\mfB$ the equality $\varphi(A\times{B})=\delta(A)\times\tau(B)$.
I call such $\varphi$ the product of $\delta$ and $\tau$.

\section{Liftings with almost all lifting invariant sections}
We begin with a known fact.
\begin{lem}\label{L6}
Let $(W,\mfA,\mcL)$ be a measurable  space with negligibles $\mcL$ and let $\xi\in\vt(\mcL)$. Assume that there exists $H\in{\mfA}$ such that $\xi(H)\cup\xi(H^c)\neq{W}$. If $\mfA\ni{K}\subset[\xi(H^c)\cup\xi(H^c)]^c$ and $\wt\xi:\mfA\to\mfA$ is defined for every $E\in\mfA$ by $\wt\xi(E)=\xi(E)\cup[{K}\cap\xi(E\cup{H^c})]$, then $\wt\xi\in\vt(\mcL)$ and $\xi(E)\subset\wt\xi(E)$ for every $E\in\mfA$.
\end{lem}
The subsequent lemma is the fundamental tool for the whole paper.
\begin{lem}\label{d1} \marginpar{d1}
Let $(X,\mfA,\mcI)$ be a complete msn possessing the cover property and
$\delta\in\vartheta(\mcI)$ be arbitrary. If $\langle
A_t\rangle_{t\in T}$ is an arbitrary collection of sets satisfying
for every $t\in T$ the inclusion $A_t\subset\delta(A_t)$, then
$\bigcup_{t\in T}A_t\in{\mfA}$ and $\bigcup_{t\in
T}A_t\subset\delta\bigl(\bigcup_{t\in T}A_t\bigr)$.
\end{lem}
\begin{proof} Let $A:\,=\bigcup_{t\in{T}}A_t$. If $F$ is an $\mfA$-measurable kernel
of $A$ (i.e. $F$ is the complement of an $\mfA$-measurable cover of $F^c$), then for each $t\in{T}$ there exists a set $N_t\in\mcI$ such that $A_t\subset F\cup N_t$.
Consequently,
$\delta(A_t)\subset\delta(F)$ for each $t\in{T}$, so that
$$
F\subset A\subset\bigcup_{t\in{T}}\delta(A_t)\subset\delta(F)\;.
$$
But then applying the density property $F=_{\mcI}\delta(F)$, one gets from the above  $A\in\mfA$. Since $A\subset\delta(F)\subset\delta(A)$ we get $\bigcup_{t\in{T}}A_t\in\mfA$ and $\bigcup_{t\in{T}}A_t\subset\delta(\bigcup_{t\in{T}}A_t)$ as required.
\end{proof}
The subsequent theorem is the main result of this section. Its proof is divided into a few lemmata.
\begin{thm}\label{Tw2}
Let $(X,\mfA,\mcI)$ and $(Y,\mfB,\mcJ)$ be complete msn possessing the cover property. Moreover, let $(X\times{Y},\mfC,\mcK)$ be their complete product satisfying the Kuratowski-Ulam property.  Assume that
 $\wt\delta\in \vt(\mcI)$ and  $\wt\tau\in \vt(\mcJ)$ are such that there
exists $\wt\varphi\in\vt(\mcK)$ with the following properties:
\begin{enumerate}
\item
$\wt\varphi(A\times B)=\wt\delta(A)\times\wt\tau(B)\qquad\mbox{for all}
\quad A\in\mfA, \, B \in \mfB$;
\item
For each $E\in\mfC$ and each
$(x,y)\in{X\times{Y}}$
$$
[\wt\varphi(E)]_x\subset
\wt\tau\bigl([\wt\varphi(E)]_x\bigr)\qquad\mbox{and}\qquad
[\wt\varphi(E)]^y\subset
\wt\delta\bigl([\wt\varphi(E)]^y\bigr)\,.
$$
\end{enumerate}
Moreover, let $\rho\in\vL(\mcI)$ and $\sigma\in\vL(\mcJ)$ be arbitrary extensions of $\wt\delta$ and $\wt\tau$ respectively.

Then there exists $\pi\in\vL(\mcK)$ such that
\begin{itemize}
\item[\rm(\ref{Tw2}.i)]
$\forall\;E\in\mfC\;\exists\; \wt{M}_E\in\mcI\;\exists\;\wt{N}_E\in\mcJ\;\forall\; x\notin \wt{M}_E\;\forall\;y\notin \wt{N}_E$
\begin{equation*}
\rho\bigl([\pi(E)]^y\bigr)=[\pi(E)]^y\;\;\&\;\;
\sigma\bigl([\pi(E)]_x\bigr)=[\pi(E)]_x\\,;
\end{equation*}
\item[\rm(\ref{Tw2}.ii)]
$\forall\;A\in\mfA\;\forall\;y\in{Y}\;\rho([\pi(A\times{Y})]^y)=\rho(A)$;
\item[\rm(\ref{Tw2}.iii)]
$\forall\;B\in\mfB\;\forall\;x\in{X}\;\sigma([\pi(X\times{B})]_x)=\sigma(B)$.
\end{itemize}
\end{thm}
\begin{proof}
Let
\begin{align*}
&X_E:=\{x\in{X}\colon [\wt\varphi(E)]_x\tr{E_x}\in\mcJ\;\&\;[\wt\varphi(E^c)]_x\tr{E_x^c}\in\mcJ\};\\
&
Y_E:=\{y\in{Y}\colon [\wt\varphi(E)]^y\tr{E^y}\in\mcI\;\&\;[\wt\varphi(E^c)]^y\tr{E^{yc}}\in\mcI\}.
\end{align*}
It follows from the KUP that $X_E^c\in\mcI$ and $Y_E^c\in\mcJ$. Moreover, $X_E=X_{E^c}$ and $Y_E=Y_{E^c}$.
\begin{lem}\label{L4}
${X_E}\cap{X_F}\subset{X_{E\cap{F}}}$ and ${X_E}\cap{X_F}\subset{X_{E\cup{F}}}$.
If $\wt\varphi\prec\varphi\in\vt(\mcK)$, then $[\varphi(E)]_x\in\mfB$ and $\bigl([\varphi(E)]_x\cup[\varphi(E^c)]_x\bigr)^c\in\mcJ$ for every $x\in{X_E}$.

\noindent Similarly for the second coordinate.
\end{lem}
\begin{proof} We have $[\wt\varphi(E\cap{F})_x=[\wt\varphi(E)]_x\cap[\wt\varphi(F)]_x\equiv(E\cap{F})_x$ and $[\wt\varphi((E\cap{F})^c)]_x\supset[\wt\varphi(E^c)]_x\cup[\wt\varphi(F^c)]_x\equiv[(E\cap{F})^c]_x$. Hence ${X_E}\cap{X_F}\subset{X_{E\cap{F}}}$. Similarly, ${X_E}\cap{X_F}\subset{X_{E\cup{F}}}$.

The statement concerning $\varphi$ is rather obvious.
\end{proof}
The above lemma will be permanently applied in all proofs without invoking to it.

 With these notations let us introduce a new family of densities:
\begin{equation*}
\varPi:\,=\left\{\varphi\in\vt(\mcK)\,\left|\
\begin{aligned}
&
(a)\;\forall\;E\in\mfC\;\wt\varphi(E)\subset\varphi(E)\\
&
(b)\;\forall\;E\in\mfC\;\forall\;x\in{X_E}\;[\varphi(E)]_x\subset\sigma\bigl([\varphi(E)]_x\bigr)\\
&
(c)\;\forall\;E\in\mfC\;\forall\;y\in{Y_E}\;[\varphi(E)]^y\subset\rho\bigl([\varphi(E)]^y\bigr)\\
&
(d)\;\forall\;A\in\mfA\;\forall\;y\in{Y}\;\rho\bigl([\varphi(A\times{Y})]^y\bigr)=\rho(A)\\
&
(e)\;\forall\;B\in\mfB\;\forall\;x\in{X}\;\sigma\bigl([\varphi(X\times{B})]_x\bigr)=\sigma(B)
\end{aligned}
\right.\right\}\,.
\end{equation*}
Let us notice first that $\wt\varphi\in\varPi$, what means that $\varPi\neq\emp$.
Ordering partially $\varPi$ by inclusion and applying the  Zorn-Kuratowski Lemma one can prove the existence of a maximal element of $\varPi$. Let $\{\varphi_{\alpha}\in\vt(\mcK)\}$ be a chain in $\varPi$. The obvious candidate for the largest element is $\varphi$ defined for each $E\in\mfC$ by $\varphi(E):=\bigcup_{\alpha\in{\mathbb A}}\varphi_{\alpha}(E)$.  One can easily check that $\varphi\in\vt(\mcK)$ (cf. \cite{mms2}).
Let $\alpha\in{\mathbb A}$ be an arbitrary index. Then,  for every $x\notin{M_E}$ $[\varphi_{\alpha}(E)]_x\subset\sigma\bigl([\varphi_{\alpha}(E)]_x\bigr)\subset\sigma\bigl([\varphi(E)]_x\bigr)$. Consequently, in virtue of Lemma \ref{d1}, $\mfB\ni[\varphi(E)]_x\subset \sigma\bigl([\varphi(E)]_x\bigr)$.  If $E=X\times{B}$, then
$\sigma\bigl([\varphi(X\times{B})]_x\bigr)\supset\bigcup_{\alpha}\sigma\bigl([\varphi_{\alpha}(X\times{B})]_x\bigr)=\sigma(B)$ and similarly,
$\sigma\bigl([\varphi(X\times{B^c})]_x\bigr)\supset\bigcup_{\alpha}\sigma\bigl([\varphi_{\alpha}(X\times{B^c})]_x\bigr)=\sigma(B^c)$. That gives the equality in $(e)$. Similarly for the second coordinate.

Let  $\pi$ be a maximal element of $\varPi$.
I am going to prove that $\pi$ is a lifting having the properties (\ref{Tw2}.i)-(\ref{Tw2}.iii) of Theorem \ref{Tw2}.
\begin{lem}\label{L3}
Assume that $\pi$ is a density and $H\in\mfC$ is such that there exists $(x_0,y_0)\notin\pi(H)\cup\pi(H^c)$. If $\wh\pi:\mfC\to\mfC$ is defined by the formula
\begin{equation*}
\wh\pi(E):=\pi(E)\cup\bigl(\{x_0,y_0\}\cap\pi(E\cup{H^c})\bigr)\label{e27},
\end{equation*}
then $\wh\pi$ is a density and $(\wh\pi,\rho,\sigma)$ satisfies (a), (d), (e).
\end{lem}
\begin{proof}
Assume that $E=A\times{Y}$ with $A\in\mfA$.Then $\rho\bigl([\wh\pi(A\times{Y})]^y\bigr)=\rho\bigl([\pi(A\times{Y})]^y\bigr)=\rho(A)$.
Similarly for the sets of the shape $X\times{B}$.

\end{proof}

\begin{lem}\label{L1}
\begin{equation}\label{e15}
{X_E}\times{Y_E}\subset\pi(E)\cup\pi(E^c)\quad\mbox{for every}\quad E\in\mfC.
\end{equation}
\end{lem}
\begin{proof}
The inclusion \eqref{e15} is obvious if $\pi(E)\cup\pi(E^c)=X\times{Y}$. So suppose that there exists $H\in\mfC$  such that $({X_H}\times{Y_H})\smi(\pi(H)\cup\pi(H^c))\neq\emp$. Since $\rho$ and $\sigma$ are liftings we have for each $(x,y)\in{X_H}\times{Y_H}$
\[
y\in\sigma\bigl([\pi(H)]_x\bigr)\cup\sigma\bigl([\pi(H^c)]_x\bigr)
 \quad\mbox{and } x\in\rho\bigl([\pi(H)]^y\bigr)\cup\rho\bigl([\pi(H^c)]^y\bigr).
\]
The proof is splitted into two steps.

(A)\qquad Assume first that there exists $(x_0,y_0)\in({X_H}\times{Y_H})\smi(\pi(H)\cup\pi(H^c))$ such that
$y_0\in\sigma\bigl([\pi(H)]_{x_0}\bigr)$ and $x_0\in\rho\bigl([\pi(H)]^{y_0}\bigr)$.

We define a new density (see Lemma \ref{L6}) setting for each $E\in\mfC$
\begin{equation}\label{e11}
\wh\pi(E):=\pi(E)\cup\bigl(\{x_0,y_0\}\cap\pi(E\cup{H^c})\bigr)
\end{equation}
If $x_0\neq{x}\in{X_E}$, then $[\wh\pi(E)]_x=[\pi(E)]_x$.
In case of $x_0$, we have the following:

$[\wh\pi(E)]_{x_0}=[\pi(E)]_{x_0}\cup\bigl(\{y_0\}\cap[\pi(E\cup{H^c})]_{x_0}\bigr)$.

If $x_0\in{X_E}$ and $y_0\in\sigma\bigl([\pi(E)]_{x_0}\bigr)$, then $[\wh\pi(E)]_{x_0}\subset\sigma\bigl([\wh\pi(E)]_{x_0}\bigr)$. So assume that $y_0\in\sigma\bigl([\pi(E^c)]_{x_0}\bigr)$. Then clearly $y_0\in\sigma\bigl([\pi(E^c\cup{H^c})]_{x_0}\bigr)$ (see Lemma \ref{L4}). Suppose that $y_0\in[\pi(E\cup{H^c})]_{x_0}$. Then
\begin{align*}
y_0&\in\sigma\bigl([\pi(E^c\cup{H^c})]_{x_0}\bigr)\cap\sigma\bigl([\pi(E\cup{H^c})]_{x_0}\bigr)\\
&=\sigma\Bigl(\bigl[\pi\bigl((E^c\cup{H^c})\cap(E\cup{H^c})\bigr)\bigr]_{x_0}\Bigr)\\
&=\sigma\Bigl(\bigl[\pi\bigl((E^c\cap{H^c})\cup({H^c}\cap{E})\cup{H^c}\bigr)\bigr]_{x_0}\Bigr)=\sigma\bigl([\pi(H^c)]_{x_0}\bigr).
\end{align*}
But $H$ and $(x_0,y_0)$ were chosen in such a way that $y_0\notin\sigma\bigl([\pi(H^c)]_{x_0}\bigr)$, and consequently $y_0\notin[\pi(E\cup{H^c})]_{x_0}$.  Hence $[\wh\pi(E)]_{x_0}\subset\sigma\bigl([\wh\pi(E)]_{x_0}\bigr)$.

In the same way one obtains the necessary inclusion for the second coordinate. That proves validity of $(b)$ and $(c)$ for $\wh\pi$.

Thus,  $\pi\subset\wh\pi\in\varPi$ and $\wh\pi\neq\pi$. This contradicts the maximality of $\pi$, and so (A) is impossible.

If  $y_0\in\sigma\bigl([\pi(H^c)]_{x_0}\bigr)$ and  $x_0\in\rho\bigl([\pi(H^c)]^{y_0}\bigr)$, then $H^c$ in the definition of $\wh\pi$ should be replaced by $H$.

In that way we came to the second possibility, that is to the contradiction of (A):
\begin{align*}
(B)\quad&\forall\;(x,y)\in({X_H}\times{Y_H})\smi[\pi(H)\cup\pi(H^c)]\\
&x\in\rho\bigl([\pi(H)]^y\bigr)
\;\&\;y\in\sigma\bigl([\pi(H^c)]_x\bigr)\quad\mbox{or}\quad{x}\in\rho\bigl([\pi(H^c)]^y\bigr)
\;\&\;y\in\sigma\bigl([\pi(H)]_x\bigr) \,.
\end{align*}
Assume that (B) is satisfied and define new set functions $\psi_{X}$ and $\psi^{Y}$ on $\mfC$ by setting
\[
[\psi_{X}(E)]_{x}:=\begin{cases}
 \sigma([\pi(E)]_{x})\quad \text{if $x\in{X_E}$;}\\
 [\pi(E)]_{x}\quad\quad\; \text{if $x\in{X_E^c}$}
\end{cases}
\]
\[
[\psi^{Y}(E)]^{y}:=\begin{cases}
 \rho([\pi(E)]^{y})\quad \text{if $y\in{Y_E}$;}\\
 [\pi(E)]^{y}\quad\quad\; \text{if $y\in{Y_E^c}$}
\end{cases}
\]
It important to notice that $\psi_{X}(E)$ and $\psi^{Y}(E)$ are for every  $E\in\mfC$  measurable sets (because they contain $\pi(E)$ and $\pi$ is a density).  If $(x,y)\in{X_H}\times{Y_H}$, then $(x,y)\in\psi_{X}(H)\cap\psi^{Y}(H)$ yields the relations $x\in\rho([\pi(H)]^{y})$ and $y\in\sigma([\pi(H)]_{x})$. But (B) forces the inclusions $\pi(H)\cap({X_H}\times{Y_H})\subset\psi_{X}(H)\cap\psi^{Y}(H)\cap({X_H}\times{Y_H})=\emp$, what is impossible, because $({X_H}\times{Y_H})^c\in\mcK$ and $\pi(H)\notin\mcK$.

The contradiction proves that (B) is impossible.

In that way we came to the conclusion of Lemma \ref{L1}.
\end{proof}

\begin{lem}\label{L5}
\begin{align}\label{e19}
&\forall\;E\in\mfC\;\Bigl(\bigl[\forall\;x\in{X_E}\;[\pi(E)]_x\cup[\pi(E^c)]_x=Y\bigr]\\
&\vee\;\bigl[\forall\;y\in{Y_E}\;[\pi(E)]^y\cup[\pi(E^c)]^y=X\bigr]\Bigr)
\end{align}
\end{lem}
\begin{proof}
Suppose that there exist $H\in\mfC$ and $(x_0,y_0)\in{X_H}\times{Y_H}$ such that
\[
[\pi(H)]_{x_0}\cup[\pi(H^c)]_{x_0}\neq{Y}\;\wedge\;[\pi(H)]^{y_0}\cup[\pi(H^c)]^{y_0}\neq{X}.
\]
Let $\wh\pi$ be given by \eqref{e11}:
\[
\wh\pi(E):=\pi(E)\cup\bigl(\{x_0,y_0\}\cap\pi(E\cup{H^c})\bigr)
\]
Without loss of generality, we may assume that $(x_0,y_0)\notin\pi(H)\cup\pi(H^c)$ (otherwise $\wh\pi=\pi$).
It follows from the proof of (A) in Lemma \ref{L1} that the condition $\sigma\bigl([\pi(H)]_{x_0}\bigr)\smi[\pi(H)]_{x_0}\neq\emp$ implies $[\wh\pi(E)]_x\subset\sigma\bigl([\wh\pi(E)]_x\bigr)$, for every $E\in\mfC$ and every $x\in{X_E}$.
Similarly,  $\rho\bigl([\pi(E)]^{y_0}\bigr)\smi[\pi(E)]^{y_0}\neq\emp$ yields $[\wh\pi(E)]^y\subset\rho\bigl([\wh\pi(E)]^y\bigr)$, for every $E\in\mfC$ and every  $y\in{Y_E}$. It follows that $\wh\pi\in\varPi$, what contradicts the maximality of $\pi$ in $\varPi$, and proves Lemma \ref{L5}.
\end{proof}
\begin{lem}\label{L8}
\begin{align*}
&\forall\;E\in\mfC\;\forall\;(x,y)\in{X_E}\times{Y_E}\\
&[\pi(E)]_x\cup[\pi(E^c)]_x=Y\;\wedge\;[\pi(E)]^y\cup[\pi(E^c)]^y=X\notag
\end{align*}
\end{lem}
\begin{proof}
It follows from the proof of Lemma \ref{L5} that  for each $E\in\mfC$ we have  either
\begin{equation}\label{e2}
\forall\;x\in{X_E}\;[\pi(E)]_x\cup[\pi(E^c)]_x=Y
\end{equation}
or
\begin{equation}\label{e3}
\forall\;y\in{Y_E}\;[\pi(E)]^y\cup[\pi(E^c)]^y=X\,.
\end{equation}
Assume that the second equality holds true for a set $H\in\mfC$, and there exists $x_1\in{X_H}$ with $[\pi(H)]_{x_1}\cup[\pi(H^c)]_{x_1}\neq{Y}$.

We have $X\times{Y_H}\subset \pi(H)\cup\pi(H^c)$, $[\pi(H)]_{x_1}\cup[\pi(H^c)]_{x_1}\supset{Y_H}$,  and $\sigma\bigl([\pi(H)]_{x_1}\bigr)\cup\sigma\bigl([\pi(H^c)]_{x_1}\bigr)=Y$. Let $y_1\in\bigl([\pi(H)]_{x_1}\cup[\pi(H^c)]_{x _1}\bigr)^c$ be a fixed point. Then $y_1\notin{Y_H}$ (If $y_1\in{Y_H}$, then $x_1\in[\pi(H)]^{y_1}\cup[\pi(H^c)]^{y_1})$, what yields $y_1\in[\pi(H)]_{x_1}\cup[\pi(H^c)]_{x _1}$, contradicting the choice of $y_1$). Let us assume that $y_1\in\rho\bigl([\pi(H)]_{x_1}\bigr)$ and set
\[
\pi_1(E):=\pi(E)\cup\bigl(\{x_1,y_1\}\cap\pi(E\cup{H^c})\bigr)\quad \mbox{if}\quad {E}\in\mfC.
\]
It is my aim to prove that $\pi_1\in\varPi$. Let $E\in\mfC$ be fixed. If $(x_1,y_1)\in\pi(E)$, then $\pi_1(E)=\pi(E)$ and the inclusions $(b)$ and $(c)$ are fulfilled, so assume that  $(x_1,y_1)\notin\pi(E)$.

\textbf{First step:}  $x_1\in{X_E}$. If \eqref{e2} is fulfilled for $E$, then the inclusion  $[\pi_1(E)]_{x_1}\subset\rho([\pi_1(E)]_{x_1})$ holds true. If \eqref{e3} is satisfied, then $x_1\in[\pi(E)]^{y_1}\cup[\pi(E^c)]^{y_1}$.  Hence $y_1\in[\pi(E^c)]_{x_1}\subset\sigma\bigl([\pi(E^c)]_{x_1}\bigr)=\sigma\bigl([\pi_1(E^c)]_{x_1}\bigr)$ and  $x_1\in[\pi(E^c)]^{y_1}\subset[\pi_1(E^c)]^{y_1}$. It follows that $y_1\notin[\pi_1(E)]_{x_1}$, what yields the inclusion  $[\pi_1(E)]_{x_1}\subset\sigma([\pi_1(E)]_{x_1})$.

\textbf{Second step:} $y_1\in{Y_E}$.   If \eqref{e3} is fulfilled for $E$, then the inclusion  $[\pi_1(E)]^{y_1}\subset\rho([\pi_1(E)]^{y_1})$ holds true.   If \eqref{e2} is satisfied, then $y_1\in[\pi(E)]_{x_1}\cup[\pi(E^c)]_{x_1}$.   Hence $x_1\in[\pi(E^c)]^{y_1}\subset\rho\bigl([\pi(E^c)]^{y_1}\bigr)=\rho\bigl([\pi_1(E^c)]^{y_1}\bigr)$ and  $y_1\in[\pi(E^c)]_{x_1}\subset[\pi_1(E^c)]_{x_1}$. It follows that $x_1\notin[\pi_1(E)]^{y_1}$, what yields the inclusion  $[\pi_1(E)]^{y_1}\subset\rho([\pi_1(E)]^{y_1})$.

As a consequence $\pi_1\in\varPi$, what gives $\pi_1=\pi$.
\end{proof}
To finish the proof of Theorem \ref{Tw2} let us notice that according to Lemma \ref{L8} if $E\in\mfC$, then
\[
X_E\times{Y}\cup{X}\times{Y_E}\subset\pi(E)\cup\pi(E^c).
\]
That means that $\pi(E)\cup\pi(E^c)$ may still not contain only some points of the set $X_E^c\times{Y_E^c}$. Suppose that there exists a set $H\in\mfC$ and $(x',y')\in (X_H^c\times{Y_H^c})\smi(\pi(H)\cup\pi(H^c))$. Define a new density $\pi'\in\vt(\mcK)$ by the formula
\[
\pi'(E):=\pi(E)\cup\bigl(\{x',y'\}\cap\pi(E\cup{H^c})\bigr)
\]
Let $E\in\mfC$ be fixed. If $x'\in{X_E}$, then, in virtue of Lemma \ref{L5}, $[\pi(E)]_{x'}=[\pi'(E)]_{x'}$
and so $[\pi'(E)]_{x'}$ satisfies $(b)$. Similarly, if $y'\in{Y_E}$, then $[\pi'(E)]^{y'}$ satisfies $(c)$.
 All together proves that $\pi'\in\varPi$, what contradicts the maximality of $\pi$. It follows that $\pi\in\vL(\mcK)$ and satisfies the requirements of Theorem \ref{Tw2}.
 That completes the whole proof.
\end{proof}

\begin{rem} \rm
One can easily notice that in order to prove Theorem \ref{Tw2}, we do not need the full strength of the assumption $(ii)$. It is quite sufficient to assume that for each $E\in\mfC$ there exist sets $K_E\in\mcI$ and $L_E\in\mcJ$ such that
$$
\forall\; x\notin{K_E}\;[\wt\varphi(E)]_x\subset
\wt\tau\bigl([\wt\varphi(E)]_x\bigr) \qquad\mbox{and}\qquad
\forall\; y\notin{L_E}\;[\wt\varphi(E)]^y\subset
\wt\delta\bigl([\wt\varphi(E)]^y\bigr)\,.
$$
\end{rem}

Let us formulate now a few important examples where Theorem \ref{Tw2} is fulfilled.
\begin{cor}\label{c1}
Let $(X,\mfA,P)$ and $(Y,\mfB,Q)$ be complete probability spaces and let $\rho\in{AG\vL(P)}$ and $\sigma\in{AG\vL(Q)}$ be arbitrary. Then there exists $\pi\in\vL(P\widehat\otimes{Q})$ such that
for each $E\in\mfA\widehat\otimes \mfB$ there exist $\wt{M_E}\in\mfA_0$
and $\wt{N_E}\in \mfB_0$ satisfying the properties (\ref{Tw2}.i)-(\ref{Tw2}.iii) of Theorem \ref{Tw2}.
\end{cor}
\begin{proof}
Assume that $\rho$ is generated by $\wt\delta\in{A}\vt(P)$ and $\sigma$ is generated by $\wt\tau\in{A}\vt(Q)$.
We define the necessary ideals by the formulae $\mcI=\mfA_0$, $\mcJ=\mfB_0$ and $\mcK=(\mfA\wh\otimes\mfB)_0$.
It has been proven in \cite[Theorem 3.1]{mms2} that the density $\wt\varphi$ satisfying the requirements of Theorem \ref{Tw2} does exist (see also Remark \ref{r1}).
\end{proof}
\begin{prop}\label{p1}
Let $(X,\mfA,P)$ and $(Y,\mfB,Q)$ be complete probability spaces and let $\rho\in{AG\vL(P)}$ and $\sigma\in{AG\vL(Q)}$ be arbitrary.
Let $\mfC\supset\mfA\otimes\mfB$ be a $\sigma$-algebra and $R:\mfC\to[0,1]$ be a complete extension of $P\otimes{Q}$ onto $\mfC$. If $\mfA\otimes\mfB$ is $R$-dense in $\mfC$, then
 there exists $\pi\in\vL(R)$ and for each $E\in\mfC$ there exist  $\wt{M_E}\in\mcB(X)_0$
and $\wt{N_E}\in \mcB(Y)_0$ satisfying the properties (\ref{Tw2}.i)-(\ref{Tw2}.iii) of Theorem \ref{Tw2}.

In particular, $\mfC$ can be taken to be generated by $\mfA\otimes\mfB$ and the family of so called two-side nil sets $\mcN:=\{E\subset{X\times{Y}}\colon E_x\in\mfB_0\;P-a.e.\;\&\;E^y\in\mfA_0\;Q-a.e.\}$.
\end{prop}
\begin{proof}
We take $\pi$ from Corollary \ref{c1} and extend it onto $\mfC$ setting $\wt\pi(F):=\pi(E)$, where $E\in\mfA\otimes\mfB$ and $R(E\tr{F})=0$.
\end{proof}
\begin{cor}\label{c10}
Let $(X,\mcS,\mcB(X),P)$ and $(Y,\mcT,\mcB(Y),Q)$ be topological measure spaces with $\tau$-additive probabilities $P$ and $Q$. Let $P\otimes_{\tau}Q$ be the $\tau$-additive extension of the direct product $P\otimes{Q}$ onto $\wh\mcB(X\times{Y})$. If $\rho\in{AG\vL}(\wh{P})$ and $\sigma\in{AG\vL}(\wh{Q})$, then there exists $\pi\in\vL(P\wh\otimes_{\tau}Q)$ such that $\pi:\wh\mcB(X\times{Y})\to\mcB(X)\wh\otimes\mcB(Y)$ and for each $E\in\wh\mcB(X\times{Y})$ there exist $\wt{M_E}\in\mcB(X)_0$
and $\wt{N_E}\in \mcB(Y)_0$ satisfying the properties (\ref{Tw2}.i)-(\ref{Tw2}.iii) of Theorem \ref{Tw2}.
\end{cor}
\begin{proof}
$\mcB(X)\wh\otimes\mcB(Y)$ is  $P\otimes_{\tau}Q$-dense in $\wh\mcB(X\times{Y})$.
\end{proof}
\begin{cor}
The same as Corollary \ref{c10}, but $P, Q$ are Radon and  $P\otimes_{\tau}Q$ is the Radon extension of $P\otimes{Q}$.
\end{cor}
\begin{cor}\label{c2}
Let $X\times Y$ be a Baire space possessing the KUP.
 Given liftings $\rho\in\vL\bigl({\mathcal
M}(X)\bigr)$ and $\sigma\in\vL\bigl({\mathcal
M}(Y)\bigr)$,   there exists a lifting
$\pi\in\vartheta\bigl({\mathcal M}(X\times Y)\bigr)$  such that
for each $E\in\mfB_c(X\times{Y})$ there exist $M_E\in{\mathcal M}(X)$
and $N_E\in {\mathcal M}(Y)$ with the following properties:
\begin{itemize}
\item[(j)]
$\forall\;x\notin{M_E}\;[\pi(E)]_x=\sigma\bigl([\pi(E)]_x\bigr)\quad\mbox{and}\quad
 \forall\;y\notin{N_E}\;[\pi(E)]^y=\rho\bigl([\pi(E)]^y\bigr)$;
\item[(jj)]
$\forall\;A\in\mfB_c(X)\;\forall\;y\in{Y}\;\rho([\pi(A\times{Y})]^y)=\rho(A)$;
\item[(jjj)]
$\forall\;B\in\mfB_c(Y)\;\forall\;x\in{X}\;\sigma([\pi(X\times{B})]_x)=\sigma(B)$.
\item[(jv)]
If $\rho$ and $\sigma$ are strong, then $\pi$ is strong.
\end{itemize}
\end{cor}
\begin{proof}
Let $\delta\in\vartheta\bigl({\mathcal M}(X)\bigr)$ and
$\tau\in\vartheta\bigl({\mathcal M}(Y)\bigr)$ be densities generating $\rho$ and $\sigma$, respectively (one may simply take $\delta=\rho$ and $\tau=\sigma$). According to \cite[Proposition 4.1]{bmms1} the density $\wt\varphi\in\vt(\mcM(X\times{Y}))$ defined by
\begin{equation}\label{e4}
\phi(E):\,=\bigcup\{\delta(A)\times\tau(B):A\times B\subset
E\quad{\mathcal M}(X\times Y) \mbox{-a.e.}\}
\end{equation}
for every $E\in{\mathfrak B}_c(X\times Y)$ satisfies the necessary requirements of Theorem \ref{Tw2} and we get $\pi$ satisfying Theorem \ref{Tw2}. If $\rho$ and $\sigma$ are strong, then also $\delta$ and $\tau$ are strong. But then $\phi$ is also strong (\cite[Proposition 4.1]{bmms1}). As a result $\pi$ is strong and that proves (iv).
\end{proof}
The methods applied in \cite{bmms1} that allowed to produce  \cite[Proposition 4.1]{bmms1}, can be used to generalize the previous result, when \cite[Proposition 2.4]{bmms1} is replaced by Lemma \ref{d1}.
\begin{cor}\label{cor3}
Assume that $(\mcI,\mcJ,\mcK)$ has the KUP and the spaces $(X,\mfA,\mcI)$ and $(Y,\mfB,\mcJ)$ have the cover property.  Moreover assume that for each $E\in\mfC\smi\mcK$ there exist $A\in\mfA\smi\mcI$ and $B\in\mfB\smi\mcJ$ such that $(A\times{B})\smi{E}\in\mcK$ (it is always so  in case of Baire spaces. See \eqref{e4}):

Given liftings $\rho\in\vL(\mcI)$ and $\sigma\in\vL(\mcJ)$,   there exists a lifting
$\pi\in\vL(\mcK)$    such that for each $E\in\mfC$ there exist $M_E\in\mcI$
and $N_E\in \mcJ$ with the following properties:
\begin{itemize}
\item[(k)]
$\forall\;x\notin{M_E}\;[\pi(E)]_x=\sigma\bigl([\pi(E)]_x\bigr)\quad\mbox{and}\quad
\forall\;y\notin{N_E}\;[\pi(E)]^y=\rho\bigl([\pi(E)]^y\bigr)$.
\item[(kk)]
$\forall\;A\in\mfA\;\forall\;y\in{Y}\;\rho([\pi(A\times{Y})]^y)=\rho(A)$;
\item[(kkk)]
$\forall\;B\in\mfB\;\forall\;x\in{X}\;\sigma([\pi(X\times{B})]_x)=\sigma(B)$.
\end{itemize}
\end{cor}
\begin{proof}
Let $\delta\in\vt(\mcI)$ and
$\tau\in\vt(\mcJ)$ be densities generating $\rho$ and $\sigma$, respectively.
The density $\wt\varphi\in\vt(\mcM(X\times{Y}))$ defined by
\[
\wt\phi(E):\,=\bigcup\{\delta(A)\times\tau(B):A\times B\subset{E}\quad{\mathcal M}(X\times Y) \mbox{-a.e.}\}
\]
satisfies the requirements of Theorem \ref{Tw2}.  The proof is similar to the proof of the corresponding part of (\cite[Proposition 4.1]{bmms1}.
\end{proof}
\section{Negative results}
If  $(\mcI,\mcJ,\mcK)$  fails the Kuratowski-Ulam property, then it may happen that no lifting with properties (\ref{Tw2}.i) exists.
\begin{ex}\rm
Let ${\mathbb L}$ be  the family of subsets of ${\mathbb R}$ of  Lebesgue measure zero and  ${\mathbb K}$ be the family of all meager subsets of ${\mathbb R}$.
We define the $\sigma$-ideal ${\mathbb K}\times{\mathbb L}$  on  ${\mathbb R}^2$ by the formula (see \cite{bh})
\[
{\mathbb K}\times{\mathbb L}:=\{E\subset{{\mathbb R}^2}\colon \exists\;B\in{\mcB({\mathbb R}^2)}\;E\subset{B}\;\&\;\{x\in{{\mathbb R}}:B_x\notin{\mathbb L}\}\in{\mathbb K}\}.
\]
According to  \cite[Example 3.6]{rz}, if   $C\subset{{\mathbb R}}$ is such that $C\in{\mathbb L}$ and ${\mathbb R}\smi{C}\in{\mathbb K}$, then the Borel set $D:=\{(x,y)\in{{\mathbb R}^2}:x+y\in{C}\}$ has the following property:
\[
\forall\;x\in{{\mathbb R}}\;D_x\in{\mathbb L}\;\&\;\forall\;y\in{{\mathbb R}}\;\;{\mathbb R}\smi{D^y}\in{\mathbb K}\,.
\]
In particular, $D\in{\mathbb K}\times{\mathbb L}$.
Let $\mcI:=[0,1]\cap{\mathbb K}$, $\mcJ:=[0,1]\cap{\mathbb L}$, $\mcK:=[0,1]^2\cap({\mathbb K}\times{\mathbb L})$ and $\mfC:=\sigma((\mcB({\mathbb R}^2)\cap[0,1]^2)\cup\mcK)$. Moreover, let $\rho\in\vL(\mcI)$ and $\sigma\in\vL(\mcJ)$ be arbitrary liftings. Suppose that there exist a lifting $\pi\in\vL(\mcK)$ and the corresponding set $N_E\in{\mathbb L}$ satisfying the first part of the equations (\ref{Tw2}.i).
If $H:=D\cap[0,1]^2$,  then $\pi(H)=\emp$. On the other hand
\begin{equation*}
\forall\;y\notin{N_H}\;[\pi(H)]^y=\rho\bigl([\pi(H)]^y\bigr)=[0,1]
\end{equation*}
and $[0,1]\times{N_H}\in\mcK$. Hence $\pi(H)=[0,1]^2$.

A similar result   can be obtained for the $\sigma$-ideal
\[
{\mathbb L}\times{\mathbb K}:=\{E\subset{{\mathbb R}^2}\colon \exists\;B\in\mcB(R^2)\;E\subset{B}\;\&\;\{x\in{\mathbb R}:B_x\notin{\mathbb K}\}\in{\mathbb L}\}.
\]
Simply the set $D$ is symmetric with respect to the straight line $y=x$. Consequently, we have
\[
\forall\;y\in{{\mathbb R}}\;D^y\in{\mathbb L}\;\&\;\forall\;x\in{{\mathbb R}}\;\;{\mathbb R}\smi{D_x}\in{\mathbb K}\,.
\]
\hfill$\Box$
\end{ex}
\begin{rem}\rm One may ask whether the sets $X_E^c$ and $Y_E^c$  in the proof of Theorem \ref{Tw2} can be empty or could be replaced for each coordinate by one set. Unfortunately, the answer is negative. If they could have been chosen empty, then - according to Theorem \ref{Tw2} -we would have for every $E\in\mfC$ and every $(x,y)\in(X\times{Y})$ the equalities
\[
[\pi(E)]_x=\sigma\bigl([\pi(E)]_x\bigr)\quad\mbox{and}\quad [\pi(E)]^y=\rho\bigl([\pi(E)]^y\bigr).
\]
If $\mfC=\mfA\wh\otimes\mfB$, in case of measure spaces, then this is impossible (see \cite[Theorem 3.5]{mms2}). Let $(X,\mfA,\mcI)$ and  $(Y,\mfB,\mcJ)$ be msn  satisfying CCC. Let $(X\times{Y},\mfC,\mcK)$ be a msn satisfying the assumptions assumed in the Introduction. If $(\mcI,\mcJ,\mcK)$ satisfies the KUP, then $\pi$ with the above properties, in general, does not exist (see \cite[Theorem 5.1]{smm18}).
\end{rem}
\begin{rem}\label{r1} \rm In general it is impossible to find a lifting in a product space possessing intermediate conditions. More precisely, it is proved in \cite[Theorem 4.3]{mms2} that if
$(X,\mfA,P)$ is a complete non-atomic and perfect probability
space and  $(Y,\mfB,Q)$ is a complete non-atomic probability space, then
there exist no liftings $\sigma\in\vL(Q)$ and
$\varphi\in\vL(P\wh\otimes{Q})$ satisfying the following
two conditions:
\[
\exists\;\overline{y}\in{Y}\; \forall\;E\in\mfA\wh\otimes\mfB\;[\varphi(E)]^{\overline{y}}\in\mfA\,.
\]
and
\[
\forall\;E\in\mfA\wh\otimes\mfB\;\exists\;
M_E\in\mfA_0\;\forall\; x\notin M_E\;
[\varphi(E)]_x=\sigma\left([\varphi(E)]_x\right).
\]
In particular, there exists no $\pi$ with all $X$-sections being lifting invariant and all $Y$-sections being measurable.

A similar observation is presented in \cite[Theorem 6.8]{bmms1} in case of Baire spaces.

The subsequent example shows that the product property of liftings may be incompatible with  (\ref{Tw2}.i).
\end{rem}
\begin{ex}\label{ex2}\rm
 Let $\delta$ be the Lebesgue density on $[0,1]$ and $\delta^2$ be the Lebesgue density on the square.  In \cite[Remark 2.7.a]{ms1}  the authors noticed that  the relations
\begin{equation}\label{e25}
[\delta^2(E)]_x=\delta\bigl([\delta^2(E)]_x\bigr)\quad{a.e.} \quad\&\quad [\delta^2(E)]^y=\delta\bigl([\delta^2(E)]^y\bigr)\quad{a.e.}
\end{equation}
fail.  The above fact can be easily translated into relation between liftings. Let $\rho$ be a lifting dominating $\delta$  and $\pi$ be a lifting dominating $\delta^2$  such that $\pi\in\rho\otimes\rho$.  Suppose that the relations
\[
[\pi(E)]_x=\rho\bigl([\pi(E)]_x\bigr)\quad{a.e.} \quad\&\quad [\pi(E)]^y=\rho\bigl([\pi(E)]^y\bigr)\quad{a.e.}
\]
hold true for every plane Lebesgue measurable set $E$.  Due to the Fubini theorem and properties of liftings, we have for Lebesgue-a.e. $x\in[0,1]$ the following sequence of equalities:
\[
[\delta^2(E)]_x\equiv\pi\bigl([\delta^2(E)]_x\bigr)=[\pi(E)]_x=
\rho\bigl([\pi(E)]_x\bigr)=\rho\bigl([\delta^2(E)]_x\bigr)\equiv\delta\bigl([\delta^2(E)]_x\bigr).
\]
It follows that \eqref{e25} holds true, contradicting  \cite[Remark 2.7.a]{ms1} .  Please notice that $\pi$ may be replaced by an arbitrary lifting $\xi$ dominating $\delta^2$ and satisfying \eqref{e25} with $\delta^2$ replaced by $\xi$.
\end{ex}
One may also ask if in Theorem \ref{Tw2} the sets $N_E$ could be replaced by one set from $\mcJ$. Unfortunately, that is also impossible (we formulate it for measures).
\begin{prop}\label{p2}
If $(X,\mfA,P)$ is a complete non-atomic and perfect probability
space and  $(Y,\mfB,Q)$ is a complete non-atomic probability space, then
there exist no liftings $\rho\in\vL(P)$, $\sigma\in\vL(Q)$ and
$\varphi\in\vL(P\wh\otimes{Q})$ satisfying the following
two conditions:
\begin{itemize}
\item [(l)]
$\varphi\in\rho\otimes\sigma$;
\item[(ll)]
$\exists\; N\in\mfB_0\;\forall\;E\in\mfA\wh\otimes\mfB\;\forall\;y\notin{N}\;
[\varphi(E)]^y=\rho\bigl([\varphi(E)]^y\bigr)$;
\item[(lll)]
$\forall\;E\in\mfA\wh\otimes\mfB\;\exists\;M_E\in\mfA_0\;\forall\;x\notin M_E\;[\varphi(E)]_x=\sigma\left([\varphi(E)]_x\right)$.
\end{itemize}
\end{prop}
\begin{proof}
Let $\mfB \ni{B}\supset{N}$ be a set of positive measure such that $\sigma(B)=B$. Instead of $X\times{Y}$ we take into account the product $X\times(Y\smi{B})$. Since $\varphi(X\times{B})=X\times{B}$, the restriction of $\varphi$  to $(X\times(Y\smi{B}),\mfA\wh\otimes\mfB|_{X\times(Y\smi{B})})$ is a lifting and similarly, the restriction of $\sigma$ to $(Y\smi{B},\mfB)$ is a lifting. In that way we came to a contradiction with Remark \ref{r1}.  The statement of the Proposition \ref{p2} follows also from Remark \ref{r1}.
\end{proof}
\begin{que}\rm  (See Example \ref{ex2})
Under the assumptions of Proposition \ref{p2}, when one may replace (ll) by $\forall\;E\in\mfA\wh\otimes\mfB\;\exists\; N_E\in\mfB_0\;\forall\;y\notin{N_E}\;
[\varphi(E)]^y=\rho\bigl([\varphi(E)]^y\bigr)$?
\end{que}


\begin{thebibliography}{9}
 \bibitem{bh} M. Balcerzak and J. Hejduk, Density topologies for products of
 $\sigma$-ideals, Real Analysis Exchange 20 (1994/95), 163-177.
\bibitem{bmms1} Burke, M. R., N. D. Macheras, K. Musia{\l} and  W. Strauss: Category products densities and liftings, Topology and its Appl. 153 (2006), 1164-1191.
\bibitem{bmms2} M. R. Burke, N. D. Macheras and W. Strauss, Marginals and the product strong lifting problem, Top. Appl. 275 (2020), 107021.
\bibitem{frd} D. H. Fremlin, Measure-additive coverings and measurable selectors, Dissertationes Math. 260 (1987).
\bibitem{it} Ionescu Tulcea, A., Ionescu Tulcea, C.:  Topics in the Theory of Lifting, Springer-Verlag, Berlin-Heidelberg-New York,  (1969).
\bibitem{ms1} N. D. Macheras and W. Strauss, Various products for Lebesgue densities, Positivity 14 (2010), 815–829.
\bibitem{mms1} N. D. Macheras, K. Musia{\l} and W. Strauss, Splitting of liftings in products of probability spaces II, JMAA 335 (2007), 213-224.
\bibitem{mu28} K. Musia{\l},  Splitting of Conditional Expectations and Liftings in Product Spaces II, Axioms (2026), 15-00157.
\bibitem{mu25}  K. Musia{\l},  Splitting of Conditional Expectations and Liftings in Product Spaces, Positivity (2024) 28:11.
\bibitem{msm22} K. Musial, W. Strauss and N. D. Macheras, Liftings for topological products of measures, Atti Sem. Mat. Fis. Univ. Modena e Reggio Emilia, LII, 69-72 (2004).
\bibitem{mms2} K. Musia{\l}, W. Strauss and  N. D. Macheras, Product liftings and densities with lifting invariant  and density invariant sections, Fund. Math. 166 (2000), 281-303.
\bibitem{rz} Rec{\l}aw, I. and Zakrzewski, P., Fubini properties of ideals, RAE 25 (1999/2000),565-578.
\bibitem{smm} Strauss, W., Macheras, N. D. and Musia{\l}, K.,  Splitting of liftings in products of probability spaces, The Annals of Prob. 32 (2004), 2389-2408.
\bibitem{smm18} W. Strauss, N. D.  Macheras and K.  Musia{\l},  Non-existence of certain
types of liftings and densities in product spaces with $\sigma$-ideals, Real Analysis Exchange 29 (2003/2004), 473-480.
\bibitem{smm2}  W. Strauss, N. D.  Macheras and K.  Musia{\l}, Liftings. In Handbook of Measure Theory vol. II. North-Holland. Ed. by E.Pap. (2002),1131-1184.

\end{thebibliography}
\end{document}